\documentclass[reqno]{amsart}

\usepackage{amssymb}
\usepackage{hyperref}
\usepackage{ifthen}
\usepackage{xargs}
\usepackage[all]{xy}
\usepackage{mathtools}

\hypersetup{colorlinks=true,linkcolor=blue}

\newcommand{\axref}[1]{(\hyperref[ax:#1]{#1})}

\newcommand{\newref}[4][]{
\ifthenelse{\equal{#1}{}}{\newtheorem{h#2}[hthm]{#4}}{\newtheorem{h#2}{#4}[#1]}
\expandafter\newcommand\csname r#2\endcsname[1]{#3~\ref{#2:##1}}
\expandafter\newcommand\csname R#2\endcsname[1]{#4~\ref{#2:##1}}
\expandafter\newcommand\csname n#2\endcsname[1]{\ref{#2:##1}}
\newenvironmentx{#2}[2][1=,2=]{
\ifthenelse{\equal{##2}{}}{\begin{h#2}}{\begin{h#2}[##2]}
\ifthenelse{\equal{##1}{}}{}{\label{#2:##1}}
}{\end{h#2}}
}

\newref[section]{thm}{Theorem}{Theorem}
\newref{lem}{Lemma}{Lemma}
\newref{prop}{Proposition}{Proposition}
\newref{cor}{Corollary}{Corollary}
\newref{cond}{Condition}{Condition}

\newtheorem*{theorem*}{Theorem}

\theoremstyle{definition}
\newref{defn}{Definition}{Definition}
\newref{example}{Example}{Example}
\newref{notation}{Notation}{Notation}

\theoremstyle{remark}
\newref{remark}{Remark}{Remark}

\numberwithin{figure}{section}

\newcommand{\nbh}{\mathcal{N}}
\newcommand{\close}[1]{\mathrel{\approx_{#1}}}
\newcommand{\Cc}{\mathrm{C}_c}
\newcommand{\cbelow}{\mathrel{\prec\!\!\prec}}

\DeclarePairedDelimiter\abs{\lvert}{\rvert}

\makeatletter
\let\oldabs\abs
\def\abs{\@ifstar{\oldabs}{\oldabs*}}
\makeatother

\begin{document}

\title{The Haar Integral on Topological Groups without Choice}

\author{Valery Isaev}

\begin{abstract}
We construct a left Haar integral on every locally compact and completely regular topological group, and prove that it is unique up to a positive scalar factor.
The proof is constructive and uses neither countable nor dependent choice, so it holds in the internal logic of every elementary topos with a natural numbers object.
Bishop gave a constructive proof for locally compact metric groups, which uses countable choice.
We follow the same approach, due to Cartan, but work with arbitrary topological groups: compact sets are replaced by totally bounded ones, and the integral is defined on uniformly continuous functions with totally bounded support.
Without choice, the covering numbers in Cartan's construction are a priori only upper reals.
We show that they are located, and obtain the integral as the limit of a Cauchy filter rather than of a sequence.
\end{abstract}

\maketitle

\section{Introduction}

Haar~\cite{haar} constructed an invariant measure on second countable locally compact groups, and Weil~\cite{weil} extended the construction to all locally compact groups.
Weil's proof selects a cluster point of a net of approximate integrals using Tychonoff's theorem, and so relies on the axiom of choice.
Cartan~\cite{cartan} gave a proof that avoids it: he showed that the approximate integrals actually converge, which gives existence and uniqueness of the Haar integral at the same time.
Alfsen~\cite{alfsen} later simplified this argument.
Bishop~\cite[Ch.~8, \S1]{bishop-bridges} made Cartan's proof constructive for locally compact metric groups.
His proof, like the rest of his measure theory, uses countable choice: limits are taken along sequences, and approximations are chosen one for each $n$.

Richman~\cite{richman-choice} argued that constructive mathematics should be developed without countable choice.
Countable choice fails in many sheaf models, and it is not validated by some type theories used for formalization.
In this paper we construct the Haar integral, and prove its uniqueness, without countable or dependent choice.
We also drop the assumption that the group is metric.

\subsection{Main results}

A topological group $G$ is \emph{locally compact} if some neighborhood of the identity is totally bounded, and \emph{completely regular} if every neighborhood of the identity contains a smaller one that is completely below it, in the sense of a scale of neighborhoods indexed by dyadic rationals.
Let $\Cc(G)$ be the Riesz space of uniformly continuous functions $G \to \mathbb{R}$ with totally bounded support.
A \emph{left Haar integral} is a positive linear functional on $\Cc(G)$ that is invariant under left translations and is not identically zero.
We prove the following (\rthm{haar-exists} and \rthm{haar-unique}).

\begin{theorem*}
Let $G$ be a locally compact and completely regular topological group.
Then $G$ has a left Haar integral $I$.
If $J$ is another left Haar integral on $G$, then $J = cI$ for some real $c > 0$.
\end{theorem*}

\subsection{Topological groups without choice}

Several standard notions have to be adjusted before this theorem can be stated and proved constructively.

Since $G$ need not be metric, we use the uniform structure given by neighborhoods of the identity.
Points $x,y$ are $V$-close if both $x^{-1}y$ and $yx^{-1}$ lie in $V$, and uniform continuity and total boundedness are defined with respect to this two-sided uniformity.
We use total boundedness instead of compactness.
In particular, we do not require $G$ to be complete, so, for example, the additive group $\mathbb{Q}$ is locally compact in our sense.

Classically, every topological group is completely regular, but the proof constructs a scale of neighborhoods step by step, using dependent choice and excluded middle.
Constructively, we assume complete regularity.
It allows us to construct Urysohn functions (\rprop{urysohn}), following the localic construction of~\cite[IV.1.4]{stone-spaces}; we also show that these functions are uniformly continuous.
From Urysohn functions we obtain functions in $\Cc(G)$ concentrated near the identity, bump functions, and partitions of unity (\rcor{cutoff}, \rcor{bump} and \rprop{unity-part}), which are what Cartan's argument needs.

\subsection{The construction}

We follow Cartan's construction as presented by Bishop.
For $f \in \Cc(G)$ with $f \ge 0$, and a nonzero $\varphi \ge 0$, the \emph{covering number} $(f~:~\varphi)$ is the infimum of $\sum_i c_i$ over all finite families with $f \le \sum_i c_i\, s_i \cdot \varphi$, where $s_i \cdot \varphi$ are left translates of $\varphi$.
Fixing a nonzero $f_0 \ge 0$, the normalized covering numbers $\Lambda_\varphi(f) = (f:\varphi)/(f_0:\varphi)$ are left-invariant and subadditive, and become approximately additive as $\varphi$ concentrates at the identity.
The Haar integral is their limit.

Two points need care without choice and excluded middle.
First, $(f:\varphi)$ is the infimum of an infinite set of reals, so a priori it is only an upper real.
We show that it is located (\rprop{located}): total boundedness allows us to discretize both the translates and the coefficients of a covering, which reduces the infimum to a finite search.
Second, we cannot choose a sequence of functions $\varphi_n$ concentrating at the identity.
Instead, we show that the sets $\{\Lambda_\varphi(f) : \varphi \text{ supported in } V\}$, for neighborhoods $V$ of the identity, form a Cauchy filter base on $\mathbb{R}$, and define $I(f)$ as its limit (\rdefn{haar-integral}).
The comparison lemma (\rlem{compare}) that gives convergence also gives uniqueness.

Our definition of total boundedness does not require the points of a net to lie in the set, unlike Bishop's.
This makes total boundedness closed under subsets, but some arguments need an extra step to discard net points far from the set (see the proofs of \rprop{located} and \rlem{translate-approx}).

\subsection{Conventions}

We work constructively without countable or dependent choice.
All results hold in the internal logic of an elementary topos with natural numbers object.
Real numbers are Dedekind reals.
A set of reals that is bounded above has a supremum only as a lower real; we say that it \emph{has a supremum} if this lower real is located, and similarly for infima.

Two real numbers $x,y$ are \emph{apart}, written $x \mathrel\# y$, if either $x < y$ or $x > y$.
The statement $x \le y$ is equivalent to $\neg(y < x)$, so it is $\neg\neg$-stable.
Hence, when the goal is an inequality or an equality between reals, we may argue by contradiction or by case distinctions such as $x \le 0 \vee x \ge 0$.

\subsection{Outline}

In Section~\ref{sec:groups}, we introduce topological groups, total boundedness, and the space $\Cc(G)$, and construct Urysohn functions and partitions of unity on completely regular groups.
In Section~\ref{sec:haar}, we define covering numbers, prove that they are located, and construct the Haar integral and prove its uniqueness.

\subsection{Use of AI}

This paper was written in collaboration with the AI coding assistant Claude Code.
This includes editorial assistance as well as substantive mathematical contributions.
The author has checked all the results and takes full responsibility for the content of the paper.

\section{Topological groups}
\label{sec:groups}

In this section, we introduce topological groups and establish the properties that we need for the construction of the Haar integral.
Since we do not assume that the group is metric, we work with the uniform structure given by neighborhoods of the identity.
We replace compact sets by totally bounded ones, define the space $\Cc(G)$ of uniformly continuous functions with totally bounded support, and show that these functions are bounded and have suprema.
We then introduce completely regular and locally compact groups.
On such groups, we construct Urysohn functions and partitions of unity.

\begin{defn}
A \emph{topological group} is a group $G$ which is also a topological space such that the group operations are continuous.
We denote the set of neighborhoods of $1$ by $\nbh$.
If $V \in \nbh$, points $x,y$ are \emph{$V$-close}, written $x \close{V} y$, if $x^{-1}y\in V$ and $yx^{-1}\in V$.
A neighborhood $V$ is \emph{symmetric} if $V = V^{-1}$.
\end{defn}

\begin{defn}
Let $G$ be a topological group.
A subset $S$ of $G$ is \emph{totally bounded} if for every $V \in \nbh$ there are $a_1, \dots, a_n \in G$, a \emph{$V$-net} of $S$, such that every $x \in S$ satisfies $a_i \close{V} x$ for some $i$.
\end{defn}

Bishop's definition of totally bounded sets is more restrictive: he requires the net points to lie in the subset \cite[Ch. 4, Definition 4.1]{bishop-bridges}.
Our definition has the advantage that subsets of totally bounded sets are totally bounded.
It is also clear that totally bounded sets are closed under finite unions.
\Rprop{tb-group} below shows that they are also closed under group operations.

\begin{lem}[tb-conj]
Let $G$ be a topological group.
If $K \subseteq G$ is totally bounded and $V \in \nbh$, there exists $W \in \nbh$ with $xWx^{-1} \subseteq V$ for all $x \in K$.
\end{lem}
\begin{proof}
The axioms of topological groups imply that there exists a symmetric $U \in \nbh$ such that $UUU \subseteq V$.
Let $a_1, \ldots, a_n$ be a $U$-net of $K$.
Let $W = \bigcap_i a_i^{-1} U a_i$.
Then for $x \in K$, we have $a_i \close{U} x$ for some $i$.
Every element of $x W x^{-1}$ is equal to $x a_i^{-1} u a_i x^{-1}$ for some $u \in U$.
Since $x a_i^{-1}$ and $a_i x^{-1}$ belong to $U$, this element belongs to $V$.
\end{proof}

\begin{prop}[tb-group]
Let $G$ be a topological group.
If $K, L \subseteq G$ are totally bounded, then so are $K^{-1}$, $aK$, $Ka$, and $KL$ for every $a \in G$.
\end{prop}
\begin{proof}
Since $x \close{V^{-1}} y$ implies $x^{-1} \close{V} y^{-1}$, a $V^{-1}$-net $a_1, \ldots, a_n$ of $K$ gives us a $V$-net $a_1^{-1}, \ldots, a_n^{-1}$ of $K^{-1}$.
The total boundedness of $aK$ and $Ka$ follows from that of $K L$ since finite sets are totally bounded.

Now, let $V \in \nbh$ be a neighborhood for which we need to find a net of $K L$.
By \rlem{tb-conj}, we have $W \in \nbh$ with $xWx^{-1} \subseteq V$ for $x \in K \cup L^{-1}$.
Let $W_1 \in \nbh$ be a neighborhood such that $W_1 W_1 \subseteq W$.
Let $a_1, \ldots, a_n$ and $b_1, \ldots, b_m$ be $W_1$-nets of $K$ and $L$, respectively.
Then $\{ a_i b_j \}_{1 \leq i \leq n, 1 \leq j \leq m}$ is a $V$-net of $K L$.
Indeed, for $x \in K$ and $y \in L$, we have $a_i \close{W_1} x$ and $b_j \close{W_1} y$ for some $i$ and $j$.
Then $x y b_j^{-1} a_i^{-1} = x(yb_j^{-1})(a_i^{-1}x)x^{-1}$ and $b_j^{-1} a_i^{-1} x y = y^{-1}(yb_j^{-1})(a_i^{-1}x)y$ belong to $V$, which shows that $a_i b_j \close{V} x y$.
\end{proof}

Now, we define the class of uniformly continuous functions with totally bounded support.
These functions form the Riesz space on which we construct the Haar integral.

\begin{defn}
Let $G$ be a topological group.
\begin{itemize}
\item $f : G \to \mathbb{R}$ is \emph{uniformly continuous} if for every $\varepsilon > 0$ there is $W \in \nbh$, a \emph{modulus} for $\varepsilon$, such that $x \close{W} y$ implies $|f(x)-f(y)| \le \varepsilon$.
\item $f$ is \emph{supported in} $K \subseteq G$ if $f(x) \mathrel\# 0$ implies $x \in K$. For $f \ge 0$ this means that $f(x) > 0$ implies $x \in K$.
\item $\Cc(G)$ is the set of uniformly continuous $f : G \to \mathbb{R}$ supported in some totally bounded set. We write $\Cc^+$ for the set of $f \in \Cc(G)$ with $f \ge 0$.
\item $G$ acts on functions on the left by $(s\cdot f)(x) = f(s^{-1}x)$.
\end{itemize}
\end{defn}

For a topological group $G$, the set $\Cc(G)$ is a Riesz space, that is, an ordered real vector space with binary meets and joins, with pointwise operations.
If $f$ and $g$ are supported in $K$ and $L$, respectively, then $f + g$, $f \vee g$, and $f \wedge g$ are supported in $K \cup L$.
Clearly, these functions are also uniformly continuous, so $\Cc(G)$ is closed under these operations.

The second part of the following proposition is a version of~\cite[Ch.~4, Cor.~4.3]{bishop-bridges} for functions over topological groups.
Bishop proves it for totally bounded metric spaces.

\begin{prop}[bound-sup]
For every $f \in \Cc(G)$,
\begin{enumerate}
\item \label{it:bounded} $f$ is bounded.
\item \label{it:sup} If there is $z \in G$ with $f(z) \geq 0$, then the image of $f$ has a supremum $\sup f \in \mathbb{R}$,
that is, for every $\varepsilon > 0$, there exists $x \in G$ such that $f(y) \leq f(x) + \varepsilon$ for all $y \in G$.
\end{enumerate}
\end{prop}
\begin{proof}
Let $K$ be a totally bounded support of $f$.

\eqref{it:bounded}
Let $a_1,\dots,a_n$ be a $W$-net of $K$, where $W$ is a modulus for $1$.
Then $|f| \le 1 + \bigvee \{ 0, |f(a_1)|, \ldots, |f(a_n)| \}$: otherwise $|f(x)| > 1$ for some $x$, so $f(x) \mathrel\# 0$, hence $x \in K$ and $a_i \close{W} x$ for some $i$,
which implies $|f(x)| \leq 1 + |f(a_i)|$.

\eqref{it:sup}
For $\varepsilon > 0$, let $W$ be a modulus for $\varepsilon/2$, and let $a_1,\ldots,a_n$ be a $W$-net of $K$.
Add $a_0 = z$ to the list and let $M = \bigvee \{ f(a_0),\ldots,f(a_n) \}$.
Then there exists $k$ such that $f(a_k) \geq M - \varepsilon/2$.

We show that $f(y) \leq f(a_k) + \varepsilon$ for every $y \in G$.
It is enough to show that $f(y) \leq M + \varepsilon/2$.
We can assume that either $f(y) = 0$ or $y$ belongs to $K$.
In the former case, the inequality holds since $M \geq 0$.
In the latter case, there exists $i$ such that $f(y) \leq f(a_i) + \varepsilon/2 \leq M + \varepsilon/2$.
\end{proof}

\begin{cor}[sup-pos]
If $f \in \Cc(G)$ and $z \in G$ are such that $f(z) \geq 0$ and $\sup f > 0$, then there exists $x \in G$ such that $f(x) > 0$.
\end{cor}
\begin{proof}
The supremum exists by \rprop{bound-sup}.\eqref{it:sup}.
This means that for every $\varepsilon > 0$, there exists $x \in G$ such that $\sup f < f(x) + \varepsilon$.
The result follows if we take $\varepsilon = \sup f$.
\end{proof}

The space $\Cc(G)$ is also closed under the following operations:

\begin{lem}[cc-closed]
Let $f, g \in \Cc(G)$, $a \in \mathbb{R}$, and $s \in G$.
Then the functions $af$, $fg$, $s \cdot f$, and $\check f(x) = f(x^{-1})$ belong to $\Cc(G)$.
\end{lem}
\begin{proof}
Let $f$ be supported in a totally bounded set $K$.
Then $af$ and $fg$ are supported in $K$, $s \cdot f$ is supported in $sK$, and $\check f$ is supported in $K^{-1}$.
The last two sets are totally bounded by \rprop{tb-group}.

Let us prove uniform continuity.
By \rprop{bound-sup}.\eqref{it:bounded}, $|f|$ and $|g|$ are bounded by some $M > 0$.
For $af$ and $fg$, the claim follows from $|af(x) - af(y)| \le |a||f(x) - f(y)|$ and $|f(x)g(x) - f(y)g(y)| \le M|f(x) - f(y)| + M|g(x) - g(y)|$.
If $W$ is a modulus of $f$ for $\varepsilon$, then $W \cap sWs^{-1}$ is a modulus of $s \cdot f$ for $\varepsilon$, since $x \close{W \cap sWs^{-1}} y$ implies $s^{-1}x \close{W} s^{-1}y$.
Finally, $W^{-1}$ is a modulus of $\check f$ for $\varepsilon$, since $x \close{W^{-1}} y$ implies $x^{-1} \close{W} y^{-1}$.
\end{proof}

Now we introduce completely regular and locally compact topological groups, which have a good supply of uniformly continuous and compactly supported functions on them.

\begin{defn}
Let $G$ be a topological group and $V,U\subseteq G$.
\begin{itemize}
\item $V$ is \emph{rather below} $U$, written $V \prec U$, if there is $N \in \nbh$ such that for every $x \in G$, either $xN \cap Nx \subseteq U$, or $xN \cap Nx$ is disjoint from $V$.
\item A \emph{scale} from $V$ to $U$ is a family $(S_q)_{q\in D}$ of subsets of $G$, indexed by the set $D$ of dyadic rationals in $[0,1]$, such that $S_0=V$, $S_1=U$, and $S_p \prec S_q$ for $p<q$.
We say that $V$ is \emph{completely below} $U$, written $V \cbelow U$, if there is a scale from $V$ to $U$.
\item $G$ is \emph{completely regular} if for every $U \in \nbh$ there is $V \in \nbh$ with $V \cbelow U$.
\item $G$ is \emph{locally compact} if some $V_0 \in \nbh$ is totally bounded.
\end{itemize}
\end{defn}

\begin{remark}
Our notion of local compactness is weaker than the usual one since we do not require any form of completeness.
For example, the additive group $\mathbb{Q}$ with its usual topology is locally compact in our sense.
Similarly, functions in $\Cc(G)$ are supported in totally bounded sets rather than in compact ones.
\end{remark}

The following proposition is a pointwise version of the localic construction of~\cite[IV.1.4]{stone-spaces}.
We also prove the uniform continuity of the constructed function, which has no localic counterpart.

\begin{prop}[urysohn][Urysohn functions]
Let $G$ be a topological group and $W,V \subseteq G$.
If $W \cbelow V$, then there is a uniformly continuous $u : G \to [0,1]$ such that $u = 1$ on $W$ and $u$ is supported in $V$.
\end{prop}
\begin{proof}
Let $(S_q)_{q\in D}$ be a scale from $W$ to $V$.
For $x\in G$, let $L_x$ be the set of rationals $r$ such that $r<0$, or $x\notin S_q$ for some $q\in D$ with $q>r$.
Let $U_x$ be the set of rationals $r$ such that $r>1$, or $x\in S_q$ for some $q\in D$ with $q<r$.
To show that $(L_x,U_x)$ is a Dedekind cut, it is enough to prove that it is located, as the other properties are trivial.
Let $r<s$ be rationals.
If $r<0$ or $s>1$, we are done.
Otherwise choose $p,q\in D$ with $r<p<q<s$, and $N$ witnessing $S_p\prec S_q$.
Either $xN\cap Nx\subseteq S_q$, so $x\in S_q$ and $s\in U_x$, or $xN\cap Nx$ is disjoint from $S_p$, so $x\notin S_p$ and $r\in L_x$.

Let $f(x) \in \mathbb{R}$ be the real defined by this cut, and put $u=1-f$.
Then $0\le f\le1$.
If $x\in W=S_0$, then every rational $r>0$ is in $U_x$, so $f(x)=0$ and $u(x)=1$.
If $u(x)>0$, then $f(x)<r<1$ for some rational $r$, so $r\in U_x$, hence $x\in S_q$ for some $q<r$, and $x\in S_q\subseteq S_1=V$.

For uniform continuity, let $n\ge1$.
For $0\le k<2^n$ let $N_k$ witness $S_{k/2^n}\prec S_{(k+1)/2^n}$, and let $N\in\nbh$ be symmetric with $N\subseteq\bigcap_kN_k$.
Let $x\close Ny$; we show $|f(x)-f(y)|\le2^{1-n}$.
This is an inequality, and $\close N$ is symmetric, so it suffices to refute $f(y)>f(x)+2^{1-n}$.
In that case there is $k$ with $f(x)<k/2^n$ and $(k+1)/2^n<f(y)$.
The first inequality gives $k/2^n\in U_x$, and $k/2^n<f(y)\le1$, so $x\in S_q$ for some $q<k/2^n$, hence $x\in S_{k/2^n}$.
The second gives $(k+1)/2^n\in L_y$, hence $y\notin S_{(k+1)/2^n}$.
But $N_k$ at the point $y$ gives $y\in yN\cap Ny\subseteq S_{(k+1)/2^n}$, or $x\notin S_{k/2^n}$, since $x\in yN\cap Ny$.
Both are contradictions.
\end{proof}

\begin{cor}[cutoff]
Let $G$ be a completely regular and locally compact topological group.
For every $V \in \nbh$, there exist $W \in \nbh$ and $u \in \Cc(G)$ such that $0 \le u \le 1$, $u$ is supported in $V$, and $u = 1$ on $W$.
\end{cor}
\begin{proof}
Let $V_0 \in \nbh$ be totally bounded.
Take $W \in \nbh$ with $W \cbelow V \cap V_0$, and $u$ from \rprop{urysohn}.
Then $u$ is supported in the totally bounded set $V_0$, so $u \in \Cc(G)$.
\end{proof}

\begin{prop}[unity-part][Partitions of unity]
Let $G$ be a completely regular and locally compact topological group and let $K \subseteq G$ be totally bounded.
Then for every $V \in \nbh$, there are $U \in \nbh$, $a_1, \ldots, a_n \in G$, and $h_1, \dots, h_n \in \Cc^+$ such that $h_i$ is supported in $a_i V$, $\sum_i h_i \le 1$, and $\sum_ih_i=1$ on $KU$.
\end{prop}
\begin{proof}
Take $u,W$ as in \rcor{cutoff} for $V$, a symmetric $U \in \nbh$ with $UU \subseteq W$, and a $U$-net $a_1,\dots,a_n$ of $K$.
Put $\psi_k = a_k \cdot u$ and $h_k = (\psi_k - \sum_{i = 1}^{k-1} h_i) \vee 0$.
Then $\psi_k$ is clearly supported in $a_k V$.
To see that $h_k$ is also supported in the same set, take $x$ such that $h_k(x) > 0$.
Then $\psi_k(x) > \sum_{i = 1}^{k-1} h_i(x) \geq 0$, hence $x$ belongs to $a_k V$.

Since $\sum_{i = 1}^k h_i = h_k + \sum_{i = 1}^{k-1} h_i = \psi_k \vee \sum_{i = 1}^{k-1} h_i$, by induction on $k$, we get
\[ \sum_{i = 1}^k h_i = \bigvee_{i = 1}^k \psi_i \vee 0. \]
It follows that $\sum_i h_i \leq 1$.
Finally, for $x = zy$ with $z \in K$ and $y \in U$, there exists $i$ such that $a_i \close{U} z$.
Then $a_i^{-1}x \in UU \subseteq W$, so $\psi_i(x) = u(a_i^{-1}x) = 1$.
It follows that $\sum_i h_i(x) = 1$.
\end{proof}

\begin{cor}[bump][Bump functions]
Let $G$ be a completely regular and locally compact topological group and let $K \subseteq G$ be totally bounded.
There are $U \in \nbh$ and $h \in \Cc(G)$ with $0 \le h \le 1$ and $h(x) = 1$ for every $x \in KU$.
\end{cor}
\begin{proof}
Take $h = \sum_i h_i$ from \rprop{unity-part}.
\end{proof}

Finally, we prove a property of uniformly continuous maps that will be useful later.
This is a version of~\cite[Ch.~8, Lemma~1.4]{bishop-bridges} for topological groups.

\begin{lem}[uni-prop-gen]
Let $G$ be a locally compact topological group.
Let $K$ be totally bounded and $W \in \nbh$.
There is a symmetric $V \in \nbh$ such that the following holds for every $\varepsilon>0$ and every $f$ supported in $K$ for which $W$ is a modulus for $\varepsilon$: for all $x \in G$ and $v \in V$,
\[ |f(xv)-f(x)| \le \varepsilon \qquad \text{and} \qquad |f(vx)-f(x)| \le \varepsilon. \]
\end{lem}
\begin{proof}
Let $V_0 \in \nbh$ be totally bounded.
The set $L=KV_0\cup V_0K$ is totally bounded by \rprop{tb-group}.
By \rlem{tb-conj}, we have a symmetric $V \subseteq W \cap V_0$ with $xVx^{-1}\subseteq W$ for all $x \in L \cup L^{-1}$.
Let $f$ and $\varepsilon$ be as stated.
Assume $|f(xv)-f(x)|>\varepsilon$.
Then $f(x)\mathrel\#0$ or $f(xv)\mathrel\#0$, so $x\in K\cup Kv^{-1}\subseteq L$.
Hence $x^{-1}(xv) \in W$ and $(xv)x^{-1} \in W$, so $x\close{W} xv$, which is a contradiction.
For $|f(vx)-f(x)|$, we get $x \in L$ in the same way, and use $x^{-1}vx\in W$ and $vxx^{-1} \in W$.
\end{proof}

\begin{cor}[uni-prop]
Let $G$ be a locally compact topological group.
For every $f \in \Cc(G)$ and every $\varepsilon>0$, there is a symmetric $V \in \nbh$ such that $|f(xv)-f(x)|\le\varepsilon$ and $|f(vx)-f(x)|\le\varepsilon$ for all $x\in G$ and $v\in V$.
\end{cor}

\section{Haar integral}
\label{sec:haar}

In this section, we construct the Haar integral and prove its uniqueness.
The construction proceeds in the following steps.
\begin{enumerate}
\item We define the covering numbers $(f:\varphi)$ and prove that they are located (\rprop{located}).
Total boundedness lets us reduce the infimum to a finite search over a discretized set of coverings.
\item We normalize the covering numbers to $\Lambda_\varphi(f) = (f:\varphi)/(f_0:\varphi)$.
These functionals are subadditive, and we show that they are approximately additive when $\varphi$ is supported in a small neighborhood of the identity (\rlem{superadd}).
\item We approximate every $f \in \Cc^+$ by linear combinations of translates of a function concentrated near the identity (\rlem{translate-approx} and \rlem{two-sided}).
\item A comparison lemma (\rlem{compare}) shows that every left-invariant, subadditive and monotone functional is determined up to a small error by such approximations.
Applied to $\Lambda_\varphi$, it shows that the values $\Lambda_\varphi(f)$ converge as $\varphi$ concentrates at the identity (\rlem{haar-cauchy}), and we define the Haar integral as their limit.
Applied to an arbitrary Haar integral, it gives uniqueness.
\end{enumerate}

Throughout this section, $G$ is a locally compact and completely regular group with $V_0 \in \nbh$ a totally bounded neighborhood.

\begin{defn}
A \emph{left Haar integral} on $G$ is a positive linear $I : \Cc(G) \to \mathbb{R}$ that is
\begin{itemize}
\item Left-invariant: $I(s\cdot f) = I(f)$ for all $s \in G$ and $f \in \Cc(G)$.
\item Nontrivial: $I(f)>0$ for some $f$.
\end{itemize}
\end{defn}

Throughout, let $P = \{ \varphi \in \Cc^+ \mid \varphi(t)>0 \text{ for some } t\}$.
For $\varphi \in P$ we have $\sup\varphi > 0$.
By \rcor{cutoff}, for every $V\in\nbh$ there is $\varphi\in P$ supported in $V$.
Functions in $P$ supported in small neighborhoods $V$ replace Bishop's functions that are ``small of order $c$''.

\begin{defn}
Let $f \in \Cc^+$ and $\varphi \in P$.
A \emph{$\varphi$-covering} of $f$ is a finite family of reals $c_i \ge 0$ and points $s_i \in G$ with $f \le \sum_i c_i\,s_i \cdot \varphi$.
Its \emph{cost} is $\sum_ic_i$.
The \emph{covering number} $(f:\varphi)$ is the infimum of the costs of $\varphi$-coverings of $f$.
\end{defn}

\begin{lem}[basic-cover]
Let $\varphi\in P$ and let $K$ be totally bounded.
There are $\gamma>0$ and points $r_1,\dots,r_m$ such that $\Theta=\sum_jr_j\cdot\varphi$ satisfies $\Theta\ge\gamma$ on $K$.
Every $f\in\Cc^+$ supported in $K$ then has a $\varphi$-covering of cost $m\sup f/\gamma$, namely $f\le(\sup f/\gamma)\,\Theta$.
Every $\varphi$-covering of any $f\in\Cc^+$ has cost at least $\sup f/\sup\varphi$.
\end{lem}
\begin{proof}
Let $\varphi(t)>0$ and $\gamma=\varphi(t)/2$.
By \rcor{uni-prop}, there is $V\in\nbh$ with $|\varphi(tv)-\varphi(t)|\le\gamma$ for $v\in V$.
Let $b_1,\dots,b_m$ be a $V$-net of $K$ and $r_j=b_jt^{-1}$.
If $x\in K$ and $b_j\close Vx$, then $(r_j\cdot\varphi)(x)=\varphi(tb_j^{-1}x)\ge\gamma$, since $b_j^{-1}x\in V$.

For the covering, suppose $f(x)>(\sup f/\gamma)\,\Theta(x)$.
Then $f(x)>0$, so $x\in K$ and $\Theta(x)\ge\gamma$, which gives $f(x)>\sup f$, a contradiction.

Finally, if $f\le\sum_ic_i\,s_i\cdot\varphi$, then $f(x)\le\sum_ic_i\sup\varphi$ for all $x$, so $\sup f\le\sup\varphi\sum_ic_i$.
\end{proof}

The following proposition is a version of~\cite[Ch.~8, Lemma~1.7]{bishop-bridges} for topological groups.

\begin{prop}[located]
For $f\in\Cc^+$ and $\varphi\in P$, the covering number $(f:\varphi)$ is located.
\end{prop}
\begin{proof}
Let $C$ be the set of costs.
We need to show that for every $\varepsilon>0$ there is $c\in C$ with $c\le c'+\varepsilon$ for all $c'\in C$.
Let $f$ be supported in a totally bounded $K$, and $\varphi$ in a totally bounded $L$.
Take $\gamma$ and $\Theta=\sum_{j=1}^mr_j\cdot\varphi$ for $K$ from \rlem{basic-cover}.
Adding further translates of $\varphi$ to $\Theta$ preserves this, so we may assume $m\ge1$.
Then $\Theta$ is supported in the totally bounded set $K_\Theta=\bigcup_jr_jL$.
Put $Y=K_\Theta L^{-1}$, which is totally bounded by \rprop{tb-group} and inhabited (if $\varphi(t)>0$, then $r_1=(r_1t)t^{-1}\in Y$), and $B_0=m\sup f/\gamma+1$, so that $B_0-1\in C$.

Fix $\varepsilon>0$, and put
\[\delta=\varepsilon/8,\qquad\eta=\frac{\varepsilon\gamma}{16mB_0},\qquad\xi = 2\eta B_0,\]
so that $2\delta+2\xi m/\gamma=\varepsilon/2$.
By \rcor{uni-prop}, choose $V\in\nbh$ with $|\varphi(vz)-\varphi(z)|\le\eta$ for all $z$ and $v\in V$.
Let $x_1,\dots,x_N$ be a $V$-net of $Y$, with $N\ge1$, let $d=\delta/N$, and let $J\in\mathbb N$ with $J\ge B_0/d$.
Let $Q=\{0,\dots,J\}^N$, a finite set.
For $M\in Q$ put
\[S_M=\sum_{k=1}^Nd\,(M_k+2)\,x_k\cdot\varphi\qquad\text{and}\qquad e(M)=\sup\,(f-S_M)^+,\]
which exists by \rprop{bound-sup}.\eqref{it:sup}.
For each of the finitely many $M\in Q$, we have either $e(M)<2\xi$ or $e(M)>\xi$; fix such a decision for each $M$, and let $Q_{\mathrm{acc}}\subseteq Q$ consist of the $M$ for which $e(M)<2\xi$ was decided.

\emph{Accepted candidates are coverings.}
Let $M\in Q_{\mathrm{acc}}$ and $T_M=S_M+(2\xi/\gamma)\Theta$.
Then $f\le T_M$: otherwise $f(x)>T_M(x)$ for some $x$, so $f(x)>0$, $x\in K$ and $\Theta(x)\ge\gamma$; hence $(f-S_M)(x)>2\xi>e(M)$, a contradiction.
The cost of $T_M$ is $c_M=d\sum_k(M_k+2)+2\xi m/\gamma$.
Consider the set $C' = \{c_M:M\in Q_{\mathrm{acc}}\}\cup\{B_0-1\} \subseteq C$.
We can choose $c \in C'$ such that $c \le \bigwedge C' + \varepsilon/2$.

\emph{Every covering is matched.}
Let $f\le S=\sum_{i=1}^nc_i\,s_i\cdot\varphi$ have cost $c'$.
We show $c\le c'+\varepsilon$.
Either $c'>B_0-1$ or $c'<B_0$.
In the first case, $c \le (B_0-1) + \varepsilon/2 < c' + \varepsilon$.
In the second case, we proceed in four steps.

(a) \emph{Pruning.}
For each $i$, let $\theta_i=\sup(\Theta (s_i\cdot\varphi))$, and split $\theta_i>0$ or $\theta_i<\eta\gamma$.
Let $I_1$ be the set of $i$ for which $\theta_i>0$ was decided.
For $i\in I_1$ there is $x$ with $\Theta(x)\varphi(s_i^{-1}x)>0$ by \rcor{sup-pos}.
Then $x\in K_\Theta$ and $s_i^{-1}x\in L$, so $s_i=x(s_i^{-1}x)^{-1}\in Y$.
For $i\notin I_1$ and $x\in K$ we have $\gamma\,\varphi(s_i^{-1}x)\le\Theta(x)\varphi(s_i^{-1}x)<\eta\gamma$, so $(s_i\cdot\varphi)(x)<\eta$.
Since $\sum_i c_i = c' < B_0$, we get $f\le\sum_{i\in I_1}c_i\,s_i\cdot\varphi+\eta B_0$ on $K$.

(b) \emph{Discretizing the points.}
For $i\in I_1$ choose $k(i)$ with $x_{k(i)}\close Vs_i$.
Then $x_{k(i)}^{-1}s_i\in V$, so for all $y$,
\[\varphi(x_{k(i)}^{-1}y)=\varphi\bigl((x_{k(i)}^{-1}s_i)(s_i^{-1}y)\bigr)\ge\varphi(s_i^{-1}y)-\eta.\]
Let $a_k=\sum_{i\in I_1,\ k(i)=k}c_i$.
Then $\sum_ka_k\le c'<B_0$ and $\sum_{i\in I_1}c_i\,s_i\cdot\varphi\le\sum_ka_k\,x_k\cdot\varphi+\eta B_0$.

(c) \emph{Discretizing the coefficients.}
For each $k$ there is an integer $M_k\ge0$ with $dM_k\le a_k\le d(M_k+2)$.
Then $M_k\le J$, so $M=(M_k)_k\in Q$.
We have $S_M\ge\sum_ka_k\,x_k\cdot\varphi$, so $f\le S_M+\xi$ on $K$ by (a) and (b).
Moreover $d\sum_k(M_k+2)\le\sum_ka_k+2Nd\le c'+2\delta$.

(d) \emph{Testing.}
We have $(f-S_M)^+\le\xi$ everywhere: otherwise $f(x)>0$ at some point where it fails, so $x\in K$, contradicting (c).
So $e(M)\le\xi$, and the decision for $M$ cannot have been $e(M)>\xi$.
Hence $M\in Q_{\mathrm{acc}}$, and $c \le c_M + \varepsilon/2 \le c'+2\delta+2\xi m/\gamma + \varepsilon/2 = c'+\varepsilon$.
\end{proof}

\begin{prop}[covering-props]
Let $f,f' \in \Cc^+$, $\varphi,\psi \in P$, $a \ge 0$, and $s \in G$.
\begin{enumerate}
\item $(s\cdot f : \varphi) = (f : \varphi)$.
\item $(af : \varphi) = a(f : \varphi)$.
\item $(f + f' : \varphi) \le (f : \varphi) + (f' : \varphi)$.
\item If $f \le f'$, then $(f : \varphi) \le (f' : \varphi)$.
\item $(f : \varphi) \le (f : \psi) (\psi : \varphi)$.
\item $\sup f / \sup \varphi \le (f : \varphi)$. In particular, $(f : \varphi) > 0$ if $f \in P$.
\item \label{it:covering-pos} If $(f : \varphi) > 0$, then $f(x) > 0$ for some $x$.
\end{enumerate}
\end{prop}
\begin{proof}
(1) If $f\le\sum_ic_i\,s_i\cdot\varphi$, then $s\cdot f\le\sum_ic_i\,(ss_i)\cdot\varphi$, with the same cost; apply this also to $s^{-1}$.

(2) Since the goal is an equality of reals, we can decide whether $a = 0$ or $a > 0$. In the first case, both sides are equal to $0$. In the second case, we have $(af : \varphi) \le a(f:\varphi)$, and the reverse holds by applying this to $1/a$.

(3) Concatenate coverings.

(4) A covering of $f'$ covers $f$.

(5) If $f\le\sum_ia_i\,r_i\cdot\psi$ and $\psi\le\sum_kb_k\,s_k\cdot\varphi$, then $f\le\sum_{i,k}a_ib_k\,(r_is_k)\cdot\varphi$, of cost $\sum_ia_i\sum_kb_k$.

(6) This is \rlem{basic-cover}.

(7) By \rlem{basic-cover}, there are $m$ and $\gamma>0$ such that $0<(f:\varphi)\le m\sup f/\gamma$.
Hence $\sup f>0$, and we conclude by \rcor{sup-pos}.
\end{proof}

For the rest of this section we fix $f_0\in P$, which exists by \rcor{cutoff}.
For $f\in\Cc^+$ and $\varphi\in P$ put
\[\Lambda_\varphi(f)=\frac{(f:\varphi)}{(f_0:\varphi)}.\]
By \rprop{covering-props}, $\Lambda_\varphi$ is left-invariant, positively homogeneous, subadditive and monotone, $\Lambda_\varphi(f_0)=1$, and
\begin{equation}\label{eq:lambda-bounds}
\frac1{(f_0:f)} \le \Lambda_\varphi(f) \qquad \text{for } f \in P, \qquad \Lambda_\varphi(f) \le (f:f_0) \qquad \text{for } f \in \Cc^+.
\end{equation}

The following lemma is a version of~\cite[Ch.~8, Lemma~1.10]{bishop-bridges} for topological groups.

\begin{lem}[superadd][Approximate linearity]
Let $f_1,\dots,f_n\in\Cc^+$, $M>0$ and $\varepsilon>0$.
There is $V\in\nbh$ such that, for every $\varphi\in P$ supported in $V$ and all $\lambda_1,\dots,\lambda_n\in[0,M]$,
\[ \Bigl|\Lambda_\varphi \Bigl(\sum_j\lambda_jf_j \Bigr)-\sum_j\lambda_j\Lambda_\varphi(f_j)\Bigr| \le \varepsilon. \]
\end{lem}
\begin{proof}
By \rprop{covering-props}, we have $\Lambda_\varphi\bigl(\sum_j\lambda_jf_j\bigr) \le \sum_j\lambda_j\Lambda_\varphi(f_j)$.
Thus, it is enough to show
\[ \sum_j\lambda_j\Lambda_\varphi(f_j)\le\Lambda_\varphi\Bigl(\sum_j\lambda_jf_j\Bigr)+\varepsilon. \]

Let $K$ be a totally bounded set supporting every $f_j$, and take $g\in\Cc^+$ with $0\le g\le1$ and $g=1$ on $K$ by \rcor{bump}.
Let $C_0=1+\sum_j(f_j:f_0)+(g:f_0)$, $\delta=\varepsilon/(4C_0)$, and choose $\eta>0$ with $nM\eta\le1$ and $nM^2C_0\eta\le\varepsilon/2$.

For $\lambda\in[0,M]^n$ put $F_\lambda=\sum_j\lambda_jf_j$, $D_\lambda=(F_\lambda+\delta g)\vee\delta$ and $h_{\lambda,j}=f_j/D_\lambda$.
Since $D_\lambda\ge\delta$, we have $h_{\lambda,j}\in\Cc^+$, supported in $K$, and
\begin{align*}
|h_{\lambda,j}(x)-h_{\lambda,j}(y)|&=\Bigl|\frac{f_j(x)-f_j(y)}{D_\lambda(x)}+f_j(y)\frac{D_\lambda(y)-D_\lambda(x)}{D_\lambda(x)D_\lambda(y)}\Bigr|\\
&\le\frac{|f_j(x)-f_j(y)|}{\delta}+\frac{\sup f_j}{\delta^2}|D_\lambda(x)-D_\lambda(y)|.
\end{align*}
Since $t\mapsto t\vee\delta$ is $1$-Lipschitz and $\lambda_i\le M$, we also have
\[|D_\lambda(x)-D_\lambda(y)|\le M\sum_i|f_i(x)-f_i(y)|+\delta|g(x)-g(y)|.\]
So there is $W\in\nbh$, independent of $\lambda$, which is a modulus of every $h_{\lambda,j}$ for $\eta$.
By \rlem{uni-prop-gen}, there is $V\in\nbh$, independent of $\lambda$, such that $|h_{\lambda,j}(sv)-h_{\lambda,j}(s)|\le\eta$ for all $s \in G$, $v\in V$, $\lambda$ and $j$.
Moreover $f_j=h_{\lambda,j}(F_\lambda+\delta g)$, because where $f_j(x)>0$ we have $x\in K$, $g(x)=1$ and $D_\lambda(x)=F_\lambda(x)+\delta g(x)$.
We also have
\begin{equation}\label{eq:hsum}
\sum_j\lambda_jh_{\lambda,j}=F_\lambda/D_\lambda\le1.
\end{equation}

Let $\varphi\in P$ be supported in $V$.
We first show that
\begin{equation}\label{eq:superadd-covering}
\sum_j\lambda_j(f_j:\varphi)\le(1+nM\eta)\,(F_\lambda+\delta g:\varphi).
\end{equation}
By definition, $(F_\lambda+\delta g:\varphi)$ is the infimum of the costs of $\varphi$-coverings of $F_\lambda+\delta g$.
So it is enough to show that $\sum_j\lambda_j(f_j:\varphi)\le(1+nM\eta)\sum_ic_i$ for every such covering, that is, for all finite families $c_i\ge0$ and $s_i\in G$ with $F_\lambda+\delta g\le\sum_ic_i\,s_i\cdot\varphi$.
Given such a covering, we claim that
\[f_j\le\sum_ic_i\bigl(h_{\lambda,j}(s_i)+\eta\bigr)\,s_i\cdot\varphi.\]
This is a pointwise inequality, so we may argue by cases.
Since $f_j=h_{\lambda,j}(F_\lambda+\delta g)$, we have $f_j(x)\le h_{\lambda,j}(x)\sum_ic_i\varphi(s_i^{-1}x)$.
For each $i$, either $\varphi(s_i^{-1}x)=0$, or $\varphi(s_i^{-1}x)>0$; in the latter case $s_i^{-1}x\in V$, so $x=s_iv$ with $v\in V$, and $h_{\lambda,j}(x)\le h_{\lambda,j}(s_i)+\eta$.
This proves the claim.
Hence $(f_j:\varphi)\le\sum_ic_i(h_{\lambda,j}(s_i)+\eta)$, and
\[\sum_j\lambda_j(f_j:\varphi)\le\sum_ic_i\Bigl(\sum_j\lambda_jh_{\lambda,j}(s_i)+nM\eta\Bigr)\le(1+nM\eta)\sum_ic_i.\]
The second inequality follows from \eqref{eq:hsum}.
This proves \eqref{eq:superadd-covering}.

By \rprop{covering-props}, $(F_\lambda+\delta g:\varphi)\le(F_\lambda:\varphi)+\delta(g:\varphi)$.
So dividing \eqref{eq:superadd-covering} by $(f_0:\varphi)$, we get
\[\sum_j\lambda_j\Lambda_\varphi(f_j)\le(1+nM\eta)\bigl(\Lambda_\varphi(F_\lambda)+\delta\Lambda_\varphi(g)\bigr).\]
By \eqref{eq:lambda-bounds}, $\Lambda_\varphi(F_\lambda) \le (F_\lambda:f_0) \leq \sum_j\lambda_j(f_j:f_0)\le MC_0$ and $\Lambda_\varphi(g) \leq (g:f_0) \le C_0$.
So the right-hand side is at most $\Lambda_\varphi(F_\lambda)+nM^2C_0\eta+2\delta C_0\le\Lambda_\varphi(F_\lambda)+\varepsilon$.
\end{proof}

The following lemma is a version of~\cite[Ch.~8, Lemma~1.11]{bishop-bridges}; the pruning step at the end is needed because, unlike Bishop's, our net points need not lie in the support.

\begin{lem}[translate-approx][Approximation by translates]
Let $f\in\Cc^+$ be supported in a totally bounded $K$, let $0<\varepsilon<\alpha$, and let $W\in\nbh$ be such that $|f(xw)-f(x)|\le\varepsilon$ for all $x\in G$ and $w\in W$.
Let $g\in P$ be supported in $W$, and let $U\in\nbh$.
Then there are $s_1,\dots,s_n\in KU$ and reals $c_1,\dots,c_n\ge0$ with
\[\Bigl|f(x)-\sum_ic_i\,(s_i\cdot g)(x)\Bigr|\le\alpha\qquad\text{for all }x\in G.\]
\end{lem}
\begin{proof}
\emph{The kernel.}
Let $\check g(y)=g(y^{-1})$; then $\check g\in P$ by \rlem{cc-closed}.
For all $s,x$ we have $g(s^{-1}x)=\check g(x^{-1}s)=(x\cdot\check g)(s)$, and
\begin{equation}\label{eq:kernel}
(f(x)-\varepsilon)\,g(s^{-1}x)\le f(s)\,g(s^{-1}x)\le(f(x)+\varepsilon)\,g(s^{-1}x).
\end{equation}
Indeed, if $g(s^{-1}x)>0$, then $x=sw$ with $w\in W$, so $|f(x)-f(s)|\le\varepsilon$.
Reading \eqref{eq:kernel} as inequalities between functions of $s$ in $\Cc^+$, we get $(f(x)-\varepsilon)^+\,(x\cdot\check g)\le f\,(x\cdot\check g)\le(f(x)+\varepsilon)\,(x\cdot\check g)$, since $f\,(x\cdot\check g)\ge0$.
Applying $\Lambda_\psi$ for $\psi\in P$, which is monotone, positively homogeneous and left-invariant, and using $(f(x)-\varepsilon)\Lambda_\psi(\check g)\le(f(x)-\varepsilon)^+\Lambda_\psi(\check g)$, we get
\begin{equation}\label{eq:kernel-int}
\bigl|f(x)\,\Lambda_\psi(\check g)-\Lambda_\psi(f\,(x\cdot\check g))\bigr|\le\varepsilon\,\Lambda_\psi(\check g)\qquad\text{for all }x \in G\text{ and }\psi \in P.
\end{equation}

\emph{Discretizing.}
Let $\eta>0$ and $\varepsilon_1>0$ be such that $(\varepsilon_1+\eta(f:f_0))(f_0:\check g)\le(\alpha-\varepsilon)/4$.
By \rcor{uni-prop}, choose a symmetric $V'\in\nbh$ with $V'\subseteq U$ and $|\check g(yv)-\check g(y)|\le\eta$ for all $y$ and $v\in V'$.
Take $a_1,\dots,a_n$ and $h_1,\dots,h_n$ for $K$ and $V'$ by \rprop{unity-part}; padding with $h_i=0$, we may assume $n\ge1$.
Then $f=\sum_ih_if$, since $\sum_ih_i=1$ on $K$.
Put $\beta_i(x) = \check g(x^{-1}a_i) = g(a_i^{-1}x) \le \sup g$.
If $h_i(s)>0$, then $s=a_iv$ with $v\in V'$, so $|\check g(x^{-1}s)-\beta_i(x)|\le\eta$.
Hence, as functions of $s$,
\[\Bigl|f\,(x\cdot\check g)-\sum_i\beta_i(x)\,h_if\Bigr|\le\eta\sum_ih_if=\eta f.\]
Apply \rlem{superadd} to $h_1f,\dots,h_nf$ with $M=\sup g$ and $\varepsilon_1$, and let $\psi\in P$ be supported in the resulting neighborhood.
By monotonicity, subadditivity and \rlem{superadd}, for every $x$,
\[\Bigl|\Lambda_\psi(f\,(x\cdot\check g))-\sum_i\beta_i(x)\Lambda_\psi(h_if)\Bigr|\le\varepsilon_1+\eta\Lambda_\psi(f)\le\varepsilon_1+\eta(f:f_0).\]
Let $c_i=\Lambda_\psi(h_if)/\Lambda_\psi(\check g)\ge0$; these are reals by \rprop{located}.
Dividing by $\Lambda_\psi(\check g)\ge1/(f_0:\check g)$ and combining with \eqref{eq:kernel-int},
\[\Bigl|f(x)-\sum_ic_i\,(a_i\cdot g)(x)\Bigr|\le\varepsilon+\frac{\alpha-\varepsilon}4\qquad\text{for all }x.\]

\emph{Pruning.}
Let $\zeta=(\alpha-\varepsilon)/(2n\sup g)$, and split $c_i>0$ or $c_i<\zeta$ for each $i$.
If $c_i>0$, then $(h_if:\psi)>0$, so $h_i(x)f(x)>0$ for some $x$ by \rprop{covering-props}.\eqref{it:covering-pos}.
Then $x\in K$ and $x\in a_iV'$, so $a_i\in KV'^{-1}=KV'\subseteq KU$.
Dropping the terms with $c_i<\zeta$ changes the sum by at most $n\zeta\sup g=(\alpha-\varepsilon)/2$.
The remaining $a_i$ are the required $s_i$, and the total error is at most $\varepsilon+3(\alpha-\varepsilon)/4\le\alpha$.
\end{proof}

The following lemma is~\cite[Ch.~8, Lemma~1.16]{bishop-bridges}, adapted to topological groups.

\begin{lem}[two-sided][Two-sided approximation]
Let $f,f'\in\Cc^+$ be supported in a totally bounded $K$.
There is $h\in\Cc^+$ such that, for every $\delta > 0$, there are $\varphi\in P$ and finite sums $S=\sum_ic_i\,s_i\cdot\varphi$, $S'=\sum_jd_j\,t_j\cdot\varphi$ with $c_i,d_j\ge0$ and
\[f\le S\le f+\delta h,\qquad f'\le S'\le f'+\delta h.\]
\end{lem}
\begin{proof}
By \rcor{bump}, take $\tilde h\in\Cc^+$ with $0\le\tilde h\le1$, $\tilde h=1$ on $K$, supported in a totally bounded $K_1$.
Again by \rcor{bump}, take $U\in\nbh$ and $h$ with $0\le h\le1$ and $h=1$ on $K_1U$.

Let $\delta > 0$, $F=f+(\delta/2)\tilde h$ and $F'=f'+(\delta/2)\tilde h$, both supported in $K_1$.
By \rcor{uni-prop}, take $W\in\nbh$ with $|F(xw)-F(x)|\le\delta/8$ and $|F'(xw)-F'(x)|\le\delta/8$ for $w\in W$.
Take $U'\in\nbh$ with $U'U'\subseteq U$, and $\varphi\in P$ supported in $W\cap U'$.
By \rlem{translate-approx} with $\varepsilon=\delta/8$ and $\alpha=\delta/4$, applied to $F$ and to $F'$ with the same $g=\varphi$, there are $S=\sum_ic_i\,s_i\cdot\varphi$ with $s_i\in K_1U'$ and $|F-S|\le\delta/4$, and similarly $S'$.

First, we have $f\le S$: otherwise $f(x)>S(x)$ for some $x$, so $f(x)>0$, $x\in K$ and $\tilde h(x)=1$; then $S(x)\ge F(x)-\delta/4=f(x)+\delta/4$, a contradiction.

Next, we have $S\le f+\delta h$: otherwise $S(x)>f(x)+\delta h(x)\ge0$, so some term $c_i\varphi(s_i^{-1}x)$ is positive.
Then $x\in s_iU'\subseteq K_1U'U'\subseteq K_1U$, so $h(x)=1$, and $S(x)\le F(x)+\delta/4 \le f(x)+3\delta/4 \le f(x)+\delta h(x)$, a contradiction.

The same argument applies to $f'$ and $S'$.
\end{proof}

For $f,h\in\Cc^+$ and $\delta>0$, a \emph{$(\delta,h)$-approximation} of $f$ consists of $\psi\in P$ and finite sums $S=\sum_ic_i\,s_i\cdot\psi$ and $S_0=\sum_jd_j\,t_j\cdot\psi$ with $c_i,d_j\ge0$ and
\[f\le S\le f+\delta h,\qquad f_0\le S_0\le f_0+\delta h.\]
We write $c=\sum_ic_i$ and $d=\sum_jd_j$.
By \rlem{two-sided} applied to $f$ and $f_0$, for every $f\in\Cc^+$ there is $h\in\Cc^+$ such that $f$ has a $(\delta,h)$-approximation for every $\delta>0$.

\begin{lem}[compare][Comparison]
Let $\Lambda : \Cc^+ \to \mathbb{R}$ be left-invariant, positively homogeneous, subadditive and monotone, with $\Lambda(f_0)=1$.
Let $f,h\in\Cc^+$, let $(\psi,S,S_0)$ be a $(\delta,h)$-approximation of $f$, and let $\eta\ge0$ be such that
\[c\,\Lambda(\psi)\le\Lambda(S)+\eta\qquad\text{and}\qquad d\,\Lambda(\psi)\le\Lambda(S_0)+\eta.\]
Then $d>0$ and, with $\rho=\eta+\delta(h:f_0)$,
\[\Bigl|\Lambda(f)-\frac cd\Bigr|\le\rho\,\bigl(1+(f:f_0)+\rho\bigr).\]
\end{lem}
\begin{proof}
If $g\le\sum_kb_k\,r_k\cdot f_0$, then $\Lambda(g)\le\sum_kb_k\Lambda(f_0)=\sum_kb_k$.
Thus, $\Lambda(g)\le(g:f_0)$ for all $g\in\Cc^+$.

Let $\lambda=\Lambda(\psi)$; we have $\Lambda(0)=0$, so $\lambda\ge0$ by monotonicity.
By subadditivity, homogeneity and left invariance, $\Lambda(S)\le c\lambda$ and $\Lambda(S_0)\le d\lambda$.
By monotonicity and subadditivity, $\Lambda(f)\le\Lambda(S)\le\Lambda(f)+\delta\Lambda(h)\le\Lambda(f)+\delta(h:f_0)$, and similarly $1\le\Lambda(S_0)\le1+\delta(h:f_0)$.
Together with the hypothesis, $|\Lambda(f)-c\lambda|\le\rho$ and $1\le d\lambda\le1+\rho$.
In particular $d\lambda>0$, so $d>0$, and $c/d\le c\lambda\le\Lambda(f)+\rho\le(f:f_0)+\rho$.
Hence
\[\Bigl|\Lambda(f)-\frac cd\Bigr|\le|\Lambda(f)-c\lambda|+\frac cd\,|d\lambda-1|\le\rho+\bigl((f:f_0)+\rho\bigr)\rho.\qedhere\]
\end{proof}

\begin{lem}[haar-cauchy][Convergence]
For $f\in\Cc^+$ and $\varepsilon>0$ there are $r \in \mathbb{R}$ and $V\in\nbh$ such that $|\Lambda_\varphi(f)-r|\le\varepsilon$ for every $\varphi\in P$ supported in $V$.
\end{lem}
\begin{proof}
Take $h\in\Cc^+$ such that $f$ has a $(\delta,h)$-approximation for every $\delta>0$.
Choose $\sigma>0$ with $\sigma\,(1+(f:f_0)+\sigma)\le\varepsilon$ and $\delta>0$ with $\delta(h:f_0)\le\sigma/2$, and a $(\delta,h)$-approximation $(\psi,S,S_0)$ of $f$.
Apply \rlem{superadd} to the functions $s_i\cdot\psi$ and $t_j\cdot\psi$, with $M=1+\max_{i,j}(c_i,d_j)$ and $\sigma/2$, and let $V$ be the resulting neighborhood.
Let $\varphi\in P$ be supported in $V$.
Taking the coefficients $c_i$ for the $s_i\cdot\psi$ and $0$ for the $t_j\cdot\psi$, and using left invariance, we get $c\,\Lambda_\varphi(\psi)\le\Lambda_\varphi(S)+\sigma/2$, and similarly $d\,\Lambda_\varphi(\psi)\le\Lambda_\varphi(S_0)+\sigma/2$.
Thus, $\Lambda_\varphi$ satisfies the hypotheses of \rlem{compare} with $\eta=\sigma/2$ and $\rho=\sigma/2+\delta(h:f_0)\le\sigma$.
So $|\Lambda_\varphi(f)-c/d|\le\sigma(1+(f:f_0)+\sigma)\le\varepsilon$, and we take $r=c/d$.
\end{proof}

\begin{defn}[haar-integral]
Let $f\in\Cc^+$.
For $V\in\nbh$, the sets $\{\Lambda_\varphi(f):\varphi\in P\text{ supported in }V\}$ are inhabited by \rcor{cutoff}, and they form a filter base on $\mathbb{R}$.
By \rlem{haar-cauchy}, this filter base is Cauchy.
We define
\[I(f)=\lim_{\varphi\to1}\Lambda_\varphi(f)\]
to be its limit.
Thus, for every $\varepsilon>0$ there is $V\in\nbh$ such that $|I(f)-\Lambda_\varphi(f)|\le\varepsilon$ for every $\varphi\in P$ supported in $V$.
\end{defn}

Finally, we are ready to prove the existence and uniqueness of the Haar integral.

\begin{thm}[haar-exists][Existence]
$I$ extends uniquely to a left Haar integral on $G$ with $I(f_0)=1$.
\end{thm}
\begin{proof}
Let $f,f'\in\Cc^+$, $a\ge0$, $s\in G$ and $\varepsilon>0$.
By \rdefn{haar-integral} and \rlem{superadd} (with $n=2$ and $M=1$) there is $\varphi\in P$ for which $I(f)$, $I(f')$, $I(f+f')$, $I(af)$ and $I(s\cdot f)$ are within $\varepsilon$ of $\Lambda_\varphi(f)$, $\Lambda_\varphi(f')$, $\Lambda_\varphi(f+f')$, $\Lambda_\varphi(af)$ and $\Lambda_\varphi(s\cdot f)$, and moreover $|\Lambda_\varphi(f+f')-\Lambda_\varphi(f)-\Lambda_\varphi(f')|\le\varepsilon$.
Since $\Lambda_\varphi(af)=a\Lambda_\varphi(f)$, $\Lambda_\varphi(s\cdot f)=\Lambda_\varphi(f)$, $\Lambda_\varphi(f)\ge0$ and $\Lambda_\varphi(f_0)=1$, and $\varepsilon$ is arbitrary, we get on $\Cc^+$:
\[I(f+f')=I(f)+I(f'),\quad I(af)=aI(f),\quad I(s\cdot f)=I(f),\quad I(f)\ge0,\quad I(f_0)=1.\]
For $f\in\Cc(G)$ put $I(f)=I(f^+)-I(f^-)$.
If $f=p-q$ with $p,q\in\Cc^+$, then $p+f^-=q+f^+$, so $I(p)-I(q)=I(f)$ by additivity.
This makes $I$ additive on $\Cc(G)$, hence $I(-f)=-I(f)$, and homogeneous for all real $a$, writing $a=a^+-a^-$ and using homogeneity for $a^\pm\ge0$ on $f^+$ and $f^-$.
It is positive, left-invariant because $(s\cdot f)^\pm=s\cdot f^\pm$, and nontrivial because $I(f_0)=1$.
Any additive extension must satisfy $I(f)=I(f^+)-I(f^-)$, which gives uniqueness.
\end{proof}

\begin{thm}[haar-unique][Uniqueness]
Let $J$ be a left Haar integral on $G$.
Then $J(f_0)>0$ and $J=J(f_0)\,I$.
\end{thm}
\begin{proof}
If $e\le\sum_kc_k\,r_k\cdot f_0$, then $J(e)\le\sum_kc_kJ(f_0)$ by positivity and left invariance; so $J(e)\le(e:f_0)J(f_0)$ for $e\in\Cc^+$.
By nontriviality there is $f_1$ with $J(f_1)>0$.
Then $0<J(f_1)\le J(f_1^+)\le(f_1^+:f_0)J(f_0)$, so $J(f_0)>0$.

Hence $J/J(f_0)$ satisfies the hypotheses of \rlem{compare} on $\Cc^+$, and so does $I$ by \rthm{haar-exists}.
For $\Lambda=J/J(f_0)$ and for $\Lambda=I$, additivity and left invariance give $c\,\Lambda(\psi)=\Lambda(S)$ and $d\,\Lambda(\psi)=\Lambda(S_0)$ for every $(\delta,h)$-approximation, so we may take $\eta=0$.
Let $f\in\Cc^+$, and take $h\in\Cc^+$ such that $f$ has a $(\delta,h)$-approximation for every $\delta>0$.
Let $\delta>0$, and take such an approximation.
With $\rho=\delta(h:f_0)$, \rlem{compare} gives
\[\Bigl|\frac{J(f)}{J(f_0)}-I(f)\Bigr|\le2\rho\,\bigl(1+(f:f_0)+\rho\bigr).\]
Since $\delta$ is arbitrary, $J(f)=J(f_0)I(f)$ on $\Cc^+$, and hence on $\Cc(G)$.
\end{proof}

\bibliographystyle{amsplain}
\bibliography{ref}

\end{document}